\documentclass[11pt,a4paper]{article}
\usepackage[T1]{fontenc}
\usepackage[utf8]{inputenc}
\usepackage[width=162mm,top=18mm,bottom=21mm,footskip=11mm]{geometry}
\usepackage{amsmath,amsthm}
\usepackage{newtxtext,newtxmath}
\usepackage{microtype}
\usepackage{xcolor}
\definecolor{ink}{RGB}{20,68,98}
\usepackage[colorlinks=true,allcolors=ink,bookmarksopen=true,
  pdfauthor={Bo-Yong Chen},
  pdftitle={The weight-lowering technique and the Ohsawa--Takegoshi extension theorem},
  pdfsubject={Weighted Bergman projections and holomorphic extension}]{hyperref}
\newcommand{\C}{\mathbb C}

\newcommand{\psh}{\operatorname{PSH}}
\newcommand{\db}{\bar\partial}

\newcommand{\norm}[2]{\lVert #1\rVert_{#2}}
\newcommand{\doi}[2]{\href{https://doi.org/#1}{\emph{#2}}}
\newtheorem*{theorem}{Theorem}

\begin{document}
\begingroup
\fontsize{10.5}{12.5}\selectfont
\relpenalty=10000
\binoppenalty=10000
\setlength{\abovedisplayskip}{5pt plus 1pt minus 1pt}
\setlength{\belowdisplayskip}{5pt plus 1pt minus 1pt}
\setlength{\abovedisplayshortskip}{2pt plus 1pt}
\setlength{\belowdisplayshortskip}{4pt plus 1pt minus 1pt}
\setlength{\topsep}{5pt plus 1pt minus 1pt}
  {\centering\fontsize{18}{20}\selectfont\bfseries
    The weight-lowering technique and the\\
    Ohsawa--Takegoshi extension theorem\par}
\vspace{.5em}
{\centering\fontsize{13}{15}\selectfont Bo-Yong Chen\par}
\vspace{.15em}
\begin{quotation}\fontsize{10}{12}\selectfont
\noindent\textsc{Abstract.}
Using the weight-lowering technique, we present a very short proof of  the (sharp) Ohsawa-Takegoshi extension theorem.
\end{quotation}
\vspace{.25em}

\noindent
The following sharp form of
the Ohsawa--Takegoshi extension theorem \cite{OT} is the disc case of
B{\l}ocki's theorem \cite[Theorem~1]{Bl}. Guan and Zhou \cite{GZ}
obtained a general optimal extension theorem. Other proofs of sharp
extension estimates use a twisted \(L^2\) inequality \cite{Oh}
or convexity of dual norms \cite{BL}. For background on H\"ormander's
estimate and the change of weight, see \cite{Ho,BC}.

\begin{theorem}
Let \(\Omega\subset\C^n\) be a pseudoconvex domain with \(|z_n|<1\)
on \(\Omega\), and let \(\varphi\in\psh(\Omega)\).
If \(f\) is holomorphic on \(\Omega\cap\{z_n=0\}\) and
\(\int_{\Omega\cap\{z_n=0\}}|f|^2e^{-\varphi}<\infty\), then \(f\)
has a holomorphic extension \(F\) to \(\Omega\) satisfying
\[
  \int_\Omega |F|^2e^{-\varphi}
  \le \pi\int_{\Omega\cap\{z_n=0\}} |f|^2e^{-\varphi}.
\]
\end{theorem}

\begin{proof}
Write \(z=(z',z_n)\). Choose pseudoconvex open sets
\(D\Subset\Omega\), \(V\Subset\Omega\cap\{z_n=0\}\) and
\(\epsilon>0\) sufficiently small so that
\[
  \overline D\cap\{|z_n|\le\epsilon\}
  \subset V\times\{|z_n|\le\epsilon\}\Subset\Omega.
\]
First regularize \(\varphi\) smoothly from above in a neighborhood of
\(\overline D\) and of the closure of the above tube, still denoting
the regularization by \(\varphi\).

Choose \(\chi\in C^\infty(\mathbb R,[0,1])\) equal to \(1\) on
\((-\infty,1/2]\) and to \(0\) on \([1,\infty)\). Put
\[
  \phi=\varphi+\log|z_n|^2,\qquad
  v=f\,\db\chi(|z_n|^2/\epsilon^2).
\]
Since \(\operatorname{supp}v\) stays away from \(\{z_n=0\}\),
H\"ormander's estimate with weight \(\phi+|z_n|^2\) shows that
\(\db u=v\) has a minimal solution \(u\) in \(L^2(D,\phi)\).
Since \(u\) is holomorphic near the hyperplane and
\(|u|^2/|z_n|^2\) is locally integrable, \(u\) vanishes on the
hyperplane. Thus
\[
  F_\epsilon=\chi(|z_n|^2/\epsilon^2)f-u
\]
is a holomorphic extension of \(f\) to \(D\). Here the cutoff term
is extended by zero outside the tube. From now on, fix \(\epsilon\)
and put
\[
  \eta=1-|z_n|^2,\qquad \psi=-\log\eta,\qquad
  \phi_k=\varphi+k\psi,\qquad
  \norm{g}{k}^2=\int_D |g|^2e^{-\phi_k}\quad(k\ge0).
\]
Since \((m+1)|z_n|^2\eta^m\le1\) and this quantity tends pointwise
to zero, dominated convergence gives \((m+1)\norm{u}{m}^2\to0\).
Moreover, \((m+1)\eta^m\,dA(z_n)\) converges weakly to
\(\pi\delta_0\) on the unit disc. Hence
\[
  \limsup_{m\to\infty}(m+1)\norm{F_\epsilon}{m}^2
  \le\pi\int_V |f|^2e^{-\varphi}.
\]

Set \(F_m=F_\epsilon\). For \(k=m,\ldots,1\), let \(P_k\) be the
orthogonal projection onto the holomorphic subspace of \(L^2(D,\phi_k)\)
and put
\[
  v_k=F_k\,d\bar z_n,\qquad
  u_k=\bar z_n F_k-P_k(\bar z_n F_k),\qquad
  F_{k-1}=\eta F_k+z_nu_k.
\]
Then \(F_{k-1}=F_k-z_nP_k(\bar z_n F_k)\) is again a holomorphic
extension of \(f\), and \(u_k\) is the minimal solution of
\(\db u_k=v_k\) in \(L^2(D,\phi_k)\). Since \(\psi\) is bounded,
\(u_ke^\psi\perp\operatorname{Ker}\db\) in \(L^2(D,\phi_k+\psi)\).
Moreover,
\begin{equation}
  \db(u_ke^\psi)=\frac{F_{k-1}}{\eta^2}\,d\bar z_n,\qquad
  i\partial\db(\phi_k+\psi)\ge
  \frac{k+1}{\eta^2}\,i\,dz_n\wedge d\bar z_n.
\end{equation}
By H\"ormander's estimate and the inequality
\(\lvert\eta F_k+z_nu_k\rvert^2
=\lvert F_k-z_nP_k(\bar z_n F_k)\rvert^2
\le\eta|F_k|^2+|u_k|^2\), we have
\begin{equation}
  (k+1)\int_D |u_k|^2e^{\psi-\phi_k}
  \le\norm{F_{k-1}}{k-1}^2
  \le\norm{F_k}{k}^2+\norm{u_k}{k-1}^2.
\end{equation}
Since \(\phi_k-\psi=\phi_{k-1}\), eliminating \(\norm{u_k}{k-1}^2\)
gives \(k\norm{F_{k-1}}{k-1}^2\le(k+1)\norm{F_k}{k}^2\). Hence
\[
  \norm{F_0}{0}^2\le2\norm{F_1}{1}^2
  \le\cdots\le(m+1)\norm{F_\epsilon}{m}^2.
\]
Letting \(m\to\infty\), then letting the regularized weights decrease
to \(\varphi\) and \(D\uparrow\Omega\), we obtain the conclusion by
a normal family argument and Fatou's lemma.
\end{proof}

\clearpage
\endgroup
\begingroup
\normalsize
\noindent\textbf{Funding.}
The author was supported by the National Natural Science Foundation of China
(No.~12271101).

\medskip
\noindent\textbf{Use of AI.}
Out of curiosity, the author shared his 2011 paper~\cite{Ch} with ChatGPT
Astra~6.3 and asked whether the Ohsawa--Takegoshi extension theorem
admitted an even shorter proof. The model eventually produced the proof given above.
The author has carefully checked the proof and takes full responsibility for its correctness.
The following remark captures the author's reaction.

\begin{center}
\begin{minipage}{.73\linewidth}
\raggedright\itshape
``If people do not believe that mathematics is simple,\\
it is only because they do not realize how complicated life is.''\par
\smallskip
{\normalfont\small\raggedleft
  ---\,John von Neumann, as recalled by Franz L.~Alt~\cite[p.~694]{Alt}\par}
\end{minipage}
\end{center}

\endgroup

\bigskip
\noindent\begin{minipage}{\linewidth}
\small
School of Mathematical Sciences, Fudan University, Shanghai, 200433, China\par
Email: \href{mailto:boychen@fudan.edu.cn}{boychen@fudan.edu.cn}
\end{minipage}
\end{document}